\documentclass[10pt]{amsart}
\usepackage{amsthm}
\usepackage{amsmath}
\usepackage{graphicx}
\usepackage{amscd,amssymb,amsthm}
\usepackage{enumerate}
\usepackage{epstopdf}
\usepackage{mathrsfs}
\usepackage{hyperref}
\usepackage{ifthen}

\newcounter{minutes}
\divide\time by 60
\newcounter{hours}
\multiply\time by 60 \addtocounter{minutes}{-\time}

\newcommand{\PP}{\mathsf{P}^{-\mu}}
\newcommand{\diff}{\mathrm{d}}
\newcommand{\od}[1]{\frac{\diff}{\diff #1}}
\newcommand{\odtwo}[1]{\frac{\diff^2}{\diff #1^2}}
\newcommand{\pd}[1]{\frac{\partial}{\partial #1}}
\newcommand{\pdmixed}[2]{\frac{\partial^2}{\partial #1\partial #2}}
\newcommand{\T}{\mathcal{T}_{\nu, \mu}}

\newtheorem{theorem}{Theorem}[section]
\newtheorem{corollary}{Corollary}[section]
\newtheorem{lemma}{Lemma}[section]

\begin{document}
\title[Tur\'an type inequalities for oscillatory Ferrers functions]{Tur\'an type inequalities for oscillatory Ferrers functions}
	
\author[\'A. Baricz]{\'Arp\'ad Baricz}
\address{Department of Economics, Babe\c{s}-Bolyai University, Cluj-Napoca 400591, Romania and Institute of Applied Mathematics, \'Obuda University, 1034 Budapest, Hungary}
\email{bariczocsi@yahoo.com}
	
\author[M.M. Rudrappa]{Manjunatha M. Rudrappa}
\address{Department of Mathematics, Indian Institute of Technology Indore, Indore 453552, India}
\email{manjunatha.m.r@icloud.com}
	
\author[S. Singh]{Sanjeev Singh}
\address{Department of Mathematics, Indian Institute of Technology Indore, Indore 453552, India}
\email{snjvsngh@iiti.ac.in}
	
\subjclass[2010]{33C05, 26D15.}
\keywords{Ferrers functions of the first kind; Riccati differential equation; Tur\'an type inequalities}
	
\maketitle
	
\begin{abstract}
Ferrers functions play a fundamental role in spherical boundary-value problems, and their rich oscillatory zero structure provides a natural setting for the study of Tur\'an type inequalities. In this note, we investigate the normalised Tur\'{a}nian associated with oscillatory Ferrers functions of the first kind. We prove that, on every interval between two successive zeros of the central Ferrers function, the normalised Tur\'{a}nian possesses a unique positive minimum, yielding a sharp Tur\'{a}n type inequality on that interval. We further show that these successive minimum values form a unimodal sequence and are ordered according to the distances of their minimisers from the origin. Finally, we derive an exact formula for the derivative of each minimum value with respect to the degree and establish conditions determining its sign.
\end{abstract}
	
\section{\bf Introduction}
	
Ferrers functions play a fundamental role in solving differential equations arising in mathematical physics, particularly those involving spherical geometry. They are indispensable in harmonic analysis on spheres, with significant applications in quantum mechanics, potential theory, and geophysics. Besides their classical applications, Ferrers functions arise in more recent work on spectral problems in Riemannian geometry, including Dirichlet eigenvalue problems on geodesic balls \cite{KK24} and Rayleigh's conjecture for clamped plates \cite{K22}. In \cite{BRSNonlocal}, the authors used the monotonicity of ratios of Ferrers and conical functions to verify partially the sufficient condition for the conjecture of Kaj\'ant\'o and Krist\'aly \cite{KK24} concerning a nonlocal eigenvalue problem. Moreover, in \cite{BRSFerrers}, the authors studied some monotonicity and convexity properties of the Ferrers functions of the first kind, and they deduced some sharp Tur\'an type inequalities with respect to the order and the degree. The present paper aims to complement these results by studying the case of oscillatory Ferrers functions of the first kind.
	
Recall that the Ferrers function of the first kind $x\mapsto\PP_\nu(x)$ of order $-\mu$ and degree $\nu$ is a solution of the self-adjoint Legendre differential equation
\begin{equation}\label{eq:LegendreEquation}
\od{x}\left[(1-x^2)(\PP_\nu)'(x)\right] +\left[\nu(\nu+1)-\frac{\mu^2}{1-x^2}\right] \PP_\nu(x)=0.
\end{equation}
Moreover, in view of \cite[eq. 14.3.1]{nist}, for $\mu\geq0$, $\nu\in\mathbb{R}$ and $x\in(-1,1)$ we have the series representation
\begin{equation*}
\PP_\nu(x)=\frac{1}{\Gamma(\mu+1)} \left(\frac{1-x}{1+x}\right)^{\mu/2} {}_2F_1\left(\nu+1,-\nu;\mu+1;\frac{1-x}{2}\right),
\end{equation*}
where ${}_2F_1$ stands for the well-known Gaussian hypergeometric function. Motivated by the recent results of Akta\c{s} and Baricz \cite{ABOscillatory} concerning the Tur\'an type inequalities for oscillatory special functions, in this paper we are going to investigate the behaviour of the normalised Tur\'an expression
\begin{equation}\label{eq:normT}
\T(x)=1-\frac{\PP_{\nu-1}(x)\PP_{\nu+1}(x)} {[\PP_\nu(x)]^2}
\end{equation}
for $\mu\geq0$, $\nu>\mu+1$ and $x\in(-1,1)$ such that $\PP_\nu(x)\ne0$. Although, in this paper the main idea of the proofs is similar to that used in \cite{ABOscillatory} for Bessel functions and other oscillatory special functions, the details of the proofs in the case of Ferrers functions are quite different, and the corresponding calculations are by no means trivial. It is worth mentioning that, in contrast to the case of Bessel functions of the first kind and general cylinder Bessel functions, the successive minimum values of the normalised Tur\'anian of Ferrers functions do not form in general a monotonic sequence, but a unimodal sequence. Moreover, we study the monotonicity of these minimum values with respect to the degree $\nu$.
	
The results of this paper complement naturally those established in \cite{BRSFerrers} and \cite{ABOscillatory}. The next section contains our main results together with some remarks, while Section 3 is devoted to their proofs.
	
\section{\bf Main results}
\subsection{Tur\'an type inequalities for Ferrers functions}
Throughout this paper, we assume that $\mu \geq 0$ and $\nu > \mu+1$. With this parameter restriction our aim is to investigate the normalized Tur\'anian expression $x \mapsto \T(x),$ defined by \eqref{eq:normT}, for every $x\in(-1,1)$ such that $\PP_\nu(x)\ne0$. For this we will repeatedly use the following recurrence relations \cite[eq. 14.10.4 and 14.10.5]{nist}
\begin{equation}\label{rec1}(1-x^2)(\PP_\nu)'(x)=(\nu-\mu)\PP_{\nu-1}(x)-\nu x \PP_\nu(x),\end{equation}
\begin{equation}\label{rec2}(1-x^2)(\PP_\nu)'(x)=-(\nu+\mu+1)\PP_{\nu+1}(x)+(\nu+1)x \PP_\nu(x)\end{equation}
and their consequence, that is the three term recurrence relation
\begin{equation*}
(\mu+\nu+1)\PP_{\nu+1}(x)=(2\nu+1)x\PP_\nu(x)-(\nu-\mu)\PP_{\nu-1}(x).
\end{equation*}
Now, we set $N=\lceil \nu-\mu \rceil$. Since $\PP_\nu$ has $N$ zeros (Lemma \ref{lemma:numberofzeros}) we write these zeros as
$$-1<x_1<x_2<\ldots<x_N<1.$$
	
\begin{theorem}\label{thm1}
Let $\mu\geq0$, $\nu>\mu+1$ and $x_1<x_2<\ldots<x_N$, where $N=\lceil\nu-\mu\rceil$, be the zeros of $\PP_\nu$ in $(-1,1)$. On every internal branch $(x_k,x_{k+1})$, the normalized Tur\'anian $\T$ has exactly one minimum point $a_k$ and
$$0<\delta_k=\T(a_k)\leq1.$$
Moreover, the minimum values are ordered by $\delta_i<\delta_j$ if and only if $|a_i|>|a_j|$. In other words, the finite sequence $\{\delta_k\}_{k=1}^{N-1}$ is unimodal, with at most two equal consecutive maximal terms. Consequently, on every interval $(x_k,x_{k+1})$ we have the following sharp Tur\'an type inequality
$$\left(\PP_\nu(x)\right)^2-\PP_{\nu-1}(x)\PP_{\nu+1}(x) \geq\delta_k\left(\PP_\nu(x)\right)^2.$$
\end{theorem}
	
\begin{figure}[htbp]
\centering
\includegraphics[width=\textwidth]{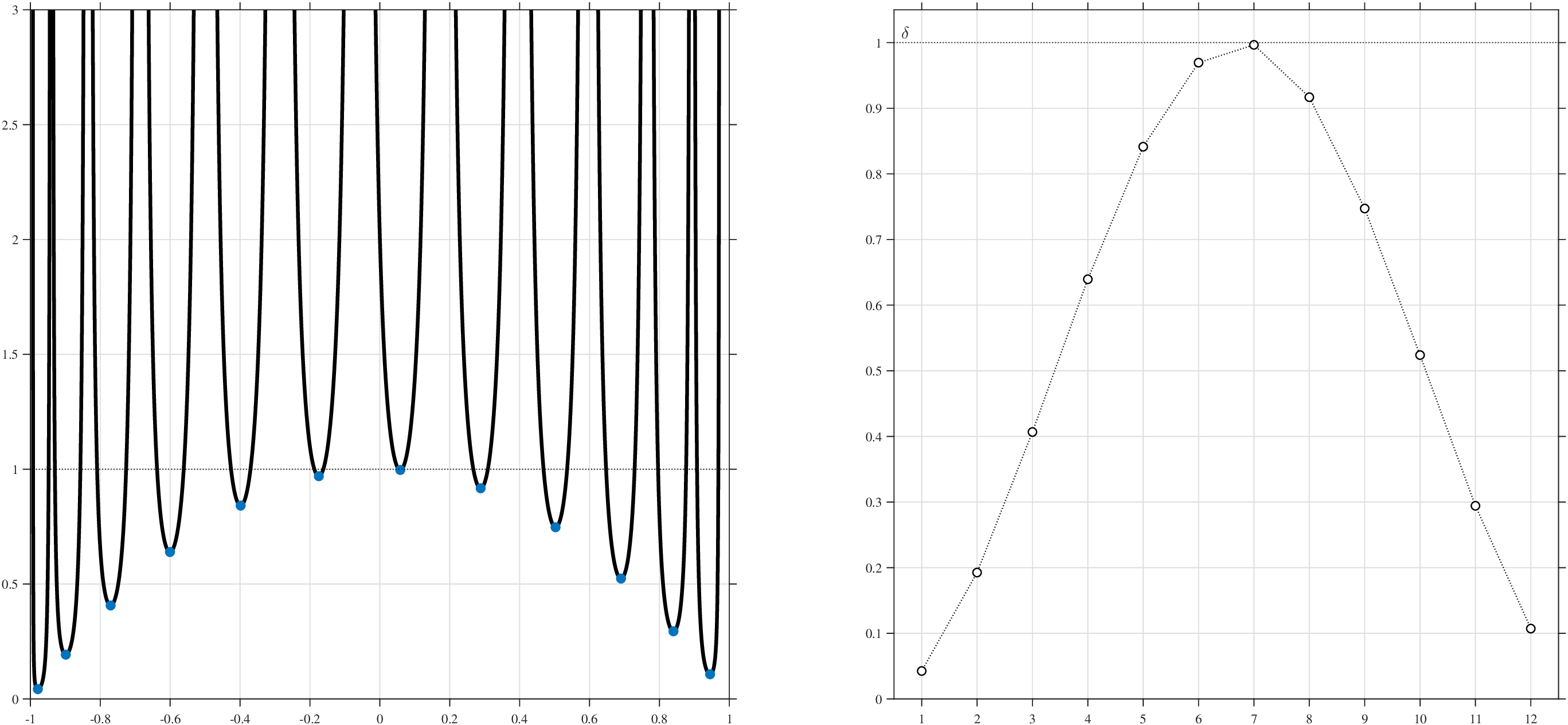}
\caption{The normalized Tur\'anian $\T$ (left) and the sequence of its minimum values $\{\delta_k\}_{k=1}^{12}$ (right) for $\mu=\frac12$ and $\nu=13$.}
\label{fig:Ferrers}
\end{figure}

Figure \ref{fig:Ferrers} illustrates the assertion of Theorem \ref{thm1} for $\mu=\frac12$ and $\nu=13$. In this case, the sequence of minimum values satisfies
$$\delta_1<\delta_2<\ldots<\delta_7 >\delta_8>\ldots>\delta_{12}.$$
	
\subsection{Monotonicity of the minimum values with respect to $\nu$}
By using \cite[eq. 14.3.21]{nist} we see that whenever $\nu-\mu=n$ is a positive integer, $\PP_\nu$ is a positive constant multiple of
$$(1-x^2)^{\mu/2} \frac{C_n^{\mu+\frac12}(x)} {C_n^{\mu+\frac12}(1)},$$
where $C_n^\mu(x)$ is the Gegenbauer polynomial. In this case, the normalised Tur\'anian is symmetric with respect to the origin. If $n$ is even, then the central branch attains its minimum at zero, and the corresponding minimum value equals 1. If $n$ is odd, then zero is a pole of $\T$ and the two central branches have equal maximal minimum values, which are strictly less than one. In particular, for fixed $\mu\geq0$, the minimum value of the first internal branch for $\nu=\mu+2$ is greater than the corresponding minimum value for $\nu=\mu+3$. This observation motivates us to study the monotonicity of the minimum values $\delta_k$ with respect to the degree $\nu$ when $\mu$ and the index $k$ are fixed.

We now fix $\mu\geq0$ and allow $\nu$ to vary. The discussion must be restricted to an open strip $m<\nu-\mu<m+1,$ $m\in\mathbb{N},$ because the number of zeros changes when $\nu-\mu$ crosses an integer. In such a strip, $\PP_\nu$ has $m+1$ zeros and the normalized Tur\'anian has $m$ internal minima.  Simplicity of the zeros and strictness of the minima imply that their locations and values depend smoothly on $\nu$.

\begin{theorem}\label{thm:monotonicity}
Let $\mu\geq0$ and $\nu>\mu+1$. For fixed $\mu$, and inside the strip $m<\nu-\mu<m+1,$ $m\in\mathbb{N},$ along each internal branch we have $\delta_k'(\nu)>0$ when $a_k<0$ and $\delta_k'(\nu)=0$ when $a_k=0$, while $\delta_k'(\nu)<0$ whenever $a_k>0$ and $\mu\in[0,\tfrac12]$.
\end{theorem}
	
The preceding theorem leaves exactly one parameter range unresolved, that is when $\mu>\frac12$ and $a_k>0.$
Based on numerical experiments, we conjecture the following: {\em Inside every fixed strip $m<\nu-\mu<m+1$, we have $\operatorname{sgn}\delta_k'(\nu)
 =-\operatorname{sgn}a_k(\nu),$ or equivalently, the negative side minima increase with the degree and the positive side
minima decrease with the degree.}

\section{\bf Proofs of the main results}
\begin{lemma}\label{lemma:numberofzeros}
If $\nu>\mu$, then $\PP_\nu$ has exactly $\lceil \nu -\mu \rceil$ zeros in $(-1,1)$. Every one of these zeros is simple.
\end{lemma}

\begin{proof}
The assertion concerning the number of zeros follows from \cite[\S14.16(ii)]{nist}. Simplicity follows from uniqueness for the differential equation \eqref{eq:LegendreEquation}; see also \cite[p. 139]{OlvASF97}.
\end{proof}
	
\begin{lemma}\label{lemma:interlace}
The function $\PP_{\nu-1}$ has $N-1$ zeros $z_1<z_2<\ldots<z_{N-1}$ and $\PP_{\nu+1}$ has $N+1$ zeros $y_1<y_2<\ldots<y_N<y_{N+1}$. Their locations satisfy $x_1<z_1<x_2<z_2<\ldots<z_{N-1}<x_N$ and $y_1<x_1<y_2<x_2<\ldots<y_N<x_N<y_{N+1}$.
\end{lemma}

\begin{proof}
By using \cite[eq. 14.10.4 and 14.10.5]{nist}, that is \eqref{rec1} and \eqref{rec2}, we obtain
\begin{equation}\label{eq:interlacingLemmaEQ1}
\PP_{\nu-1}(x_k)=\frac{1-x_k^2}{\nu-\mu}(\PP_\nu)'(x_k),
\end{equation}
\begin{equation}\label{eq:interlacingLemmaEQ2}
\PP_{\nu+1}(x_k)=-\frac{1-x_k^2}{\nu+\mu+1}(\PP_\nu)'(x_k).
\end{equation}
Since all $x_k$ are simple, the signs of $(\PP_\nu)'(x_k)$ alternate. Thus both sequences $\{\PP_{\nu-1}(x_k)\}_{k=1}^N$ and $\{\PP_{\nu+1}(x_k)\}_{k=1}^N$ alternate in sign. By continuity, each function has at least one zero in every interval $(x_k, x_{k+1})$ where $k \in \{1,\dots, N-1\}$. Lemma \ref{lemma:numberofzeros} shows that $\PP_{\nu-1}$ has $N-1$ zeros and $\PP_{\nu+1}$ has $N+1$ zeros. Thus we have $x_k<z_k<x_{k+1}, \quad k \in \{1,\dots,N-1\}$.
		
Now, we show that $y_1<x_1$ and $x_N<y_{N+1}$. From \cite[eq. 14.8.1]{nist} we verify that $\PP_\nu$ and $\PP_{\nu+1}$ are positive near $1$. Hence, $(\PP_\nu)'(x_N)>0$ and \eqref{eq:interlacingLemmaEQ2} implies $\PP_{\nu+1}(x_N)<0$. Therefore it has a zero in $(x_N,1)$, namely $y_{N+1}$. As $x$ moves from $1$ to $-1$, the function $\PP_\nu$ changes its sign at each of its $N$ simple zeros. Thus, starting from a positive sign near $1$, after $N$ flips, the sign of $\PP_\nu$ near $-1$ is $(-1)^N$. Similarly, the sign of $\PP_{\nu+1}$ is $(-1)^{N+1}$ near $-1$. Also, the sign of $(\PP_\nu)'(x_1)$ is $(-1)^{N-1}$ and hence \eqref{eq:interlacingLemmaEQ2} implies the sign of $\PP_{\nu+1}(x_1)$ is $(-1)^N$. Consequently $\PP_{\nu+1}$ has a zero in $(-1, x_1)$, namely $y_1$. Thus we have $y_k<x_k<y_{k+1}, \quad k \in \{1,\dots,N\}$.
\end{proof}
	
\begin{lemma}\label{lemma:localGlobalminimumof T}
On every internal branch $(x_k,x_{k+1})$, $k\in\{1,\dots,N-1\}$, the function $\T$ has exactly one local minimum. This point is also its global minimum on $(x_k,x_{k+1})$.
\end{lemma}

\begin{proof}
We first observe that every zero $x_k$ of $\PP_\nu$ is a second order positive pole of $\T$. From \eqref{eq:interlacingLemmaEQ1} and \eqref{eq:interlacingLemmaEQ2} we obtain
$$ \PP_{\nu-1}(x_k) \PP_{\nu+1}(x_k)=-\frac{(1-x_{k}^{2})^{2}}{(\nu-\mu)(\nu+\mu+1)}\left[(\PP_\nu)'(x_k)\right]^2 < 0.$$
Consequently, we arrive at
$$\lim_{x \nearrow x_{k}} \T(x)= \lim_{x \searrow x_{k}} \T(x)= \infty.$$
Thus there exists an interior global minimum on each interval $(x_k, x_{k+1})$. Now, we will show that there is only one minimum on each branch of the interval. By the interlacing property, $\PP_{\nu-1}$ and $\PP_{\nu+1}$ each have one zero in $(x_k,x_{k+1})$. Suppose first that these zeros are distinct, and denote them by $a<b$. In view of \eqref{eq:LegendreEquation}, we arrive at the Riccati ordinary differential equation
$$L_\nu'(x)=-L_\nu^2(x)+\frac{2x}{1-x^2}L_\nu(x) -\frac{\nu(\nu+1)}{1-x^2}+\frac{\mu^2}{(1-x^2)^2},$$
where
$$L_\nu(x)=(\PP_\nu)'(x)/\PP_\nu(x).$$
This in turn implies that
$$Q_\nu(x)=L_{\nu-1}(x)+L_{\nu+1}(x)-2L_\nu(x)$$
satisfies
$$Q_\nu'(x)=-\left(L_{\nu-1}^2(x)+L_{\nu+1}^2(x) -2L_\nu^2(x)\right)+\frac{2x}{1-x^2}Q_\nu(x)-\frac{2}{1-x^2}.$$
On the other hand, at a zero of $Q_\nu$, denoted by $x^0$, we clearly have that $2L_\nu(x^0)=L_{\nu-1}(x^0)+L_{\nu+1}(x^0)$, and then we arrive at
$$Q_\nu'(x^0)=-\frac12\left(L_{\nu-1}(x^0)-L_{\nu+1}(x^0)\right)^2 -\frac{2}{1-(x^0)^2}<0.$$
Now, observe that $\lim_{x\searrow a}Q_\nu(x)=\infty$ and $\lim_{x\nearrow b}Q_\nu(x)=-\infty$. On the other hand, let us consider
$$S_\nu(x)=\frac{\PP_{\nu-1}(x)\PP_{\nu+1}(x)}{[\PP_\nu(x)]^2}.$$
Since the denominator is positive and the numerator has two distinct simple zeros $a$ and $b$, we have $S_\nu(a)=0$ and $S_\nu(x)>0$ immediately to the right of $a$. Since $a$ is a simple zero, $S_\nu'(a)>0$. Therefore, $Q_\nu(x)={S_\nu'(x)}/{S_\nu(x)} \to \infty $ as $x \searrow a$. With similar arguments we can see that $Q_\nu(x)={S_\nu'(x)}/{S_\nu(x)} \to -\infty $ as $x \nearrow b$. By continuity, $Q_\nu$ must vanish at least once in $(a,b)$, and since at every regular zero $x^0$ of $Q_\nu$ we have $Q_\nu'(x^0)<0$, and thus we obtain that the zero of $Q_\nu$ is unique. If we suppose for contradiction that $Q_\nu$ has two zeros $c_1<c_2$, then we have that $Q_\nu(x)<0$ in the right neighbourhood of $c_1$ and $Q_\nu(x)>0$ in the left neighbourhood of $c_2$. Thus, somewhere between $c_1$ and $c_2$, $Q_\nu$ would have to change sign, which would require a crossing. However, this is impossible as every zero satisfies $Q_\nu'(x)<0$. Since $x_k$ is a simple zero, Taylor's formulas near $x_k$ and $x_{k+1}$ with continuity of $Q_{\nu}$ and negative sign of $Q_\nu'$ at every zero show there are no zeros of $Q_{\nu}$ in $(x_k, a)$ and $(b, x_{k+1})$. Now, let $x^0$ be the unique zero of $Q_\nu$. Differentiating, we arrive at
$$\T'(x)=-S_\nu(x)\cdot Q_\nu(x)$$
and thus
$$\T''(x)=-S_\nu'(x)\cdot Q_\nu(x)-S_\nu(x)\cdot Q_\nu'(x).$$
Since $S_\nu(x^0)>0$ because $x^0\in(a,b)$ and $Q_\nu'(x^0)<0$, we arrive at $\T''(x^0)>0$, that is, $x^0$ is a strict local minimum. Any regular critical point in a region where $S_\nu(x)<0$ would instead satisfy $\T''(x)<0$ and would be a maximum. It remains to consider a common zero of $\PP_{\nu-1}$ and $\PP_{\nu+1}$. The recurrence relations \eqref{rec1} and \eqref{rec2} show that such a zero inside $(x_k,x_{k+1})$ can only be $x=0$. In this case $S_\nu(x)<0$ away from the common zero, while $S_\nu(0)=0$. Consequently $\T(x)>1$ away from zero and $\T(0)=1$. Thus $x=0$ is again the unique minimum.
\end{proof}
	
\begin{lemma}
For every $k\in\{1,\dots,N-1\}$ we have $\T(x)>0$ for all $x\in(x_k,x_{k+1})$. If we denote the unique minimum point by $a_k$ and its value by
$$\delta_k=\T(a_k),$$
then in particular we have that $\delta_k>0$ for every $k\in\{1,\dots,N-1\}$.
\end{lemma}

\begin{proof}
Let
$$y_\nu(x)=\frac{\PP_{\nu-1}(x)}{\PP_\nu(x)}.$$
Observe that $y_\nu$ satisfies the Riccati differential equation
$$(1-x^2)y_\nu'(x)=-(\nu+\mu)+2\nu xy_\nu(x)-(\nu-\mu)y_\nu^2(x)$$
and satisfies the following identity
$$(\nu+\mu+1)\T(x)=(\nu-\mu)y_\nu^2(x)-(2\nu+1)xy_\nu(x)+(\nu+\mu+1).$$
These follow from the recurrence relations \eqref{rec1} and \eqref{rec2} of $\PP_\nu(x)$. Thus, at a zero of $\T(x)$ we arrive at
\begin{equation}\label{eq:lemma:PostiveTuranEQ1}
(\nu-\mu)y_\nu^2(x)-(2\nu+1)xy_\nu(x)+\nu+\mu+1=0.
\end{equation}
On the other hand, substitution in the Riccati differential equation yields
$$(1-x^2)y_\nu'(x)=1-xy_\nu(x).$$
Now, differentiating $(\nu+\mu+1)\T(x)$ and simplifying at a zero yields
$$\T'(x)=-\frac{(2\mu+1)(y_\nu(x)-x)}{(\nu+\mu+1)(1-x^2)}.$$
This means that the sign of $\T'(x)$ is opposite to the sign of $y_\nu(x)-x$. It remains only to determine the sign of $y_\nu(x)-x$. If we denote by $d_\nu(x)=y_\nu(x)-x$, then equation \eqref{eq:lemma:PostiveTuranEQ1} shows that
\begin{equation}\label{eq:lemma:PositiveTuranEQ2}
(\nu-\mu)d_\nu^2(x)-(2\mu+1)xd_\nu(x)+(\nu+\mu+1)(1-x^2)=0.
\end{equation}
Considering this as a quadratic equation for the quantity $d_\nu(x)=y_\nu(x)-x$, its two possible values have product $(\nu+\mu+1)(1-x^2)/(\nu-\mu)>0$ and sum ${(2\mu+1)x}/{(\nu-\mu)}.$ The positive product means that the two real values have the same sign, and their sum has the sign of $x$. Therefore, both $y_\nu(x)-x$ and $x$ have the same sign. Therefore, if $x<0$ we have $\T'(x)>0$ and if $x>0$, then $\T'(x)<0$. Notice that \eqref{eq:lemma:PositiveTuranEQ2} shows that the normalised Tur\'anian cannot vanish at $x=0$. With this we have shown that at every zero of $\T(x)$ we clearly have that if $x\leq0$, then $\T'(x)\geq0$. If a branch contains zero, then the Tur\'anian is positive at zero whenever it is finite, and we can apply the preceding argument on the two sides. If zero is a pole, it is a branch endpoint rather than an interior point.
\end{proof}
	
\begin{proof}[\bf Proof of Theorem \ref{thm1}]
Let us consider the functions
$$r_\nu(x)=(1-x^2)\frac{(\PP_\nu)'(x)}{\PP_\nu(x)} \quad\text{and}\quad \rho_\nu(x)=r_\nu(x)-\frac{x}{2}.$$
By using the recurrence relations \eqref{rec1} and \eqref{rec2}, we arrive at
$$\frac{\PP_{\nu-1}(x)}{\PP_\nu(x)}
=\frac{r_\nu(x)+\nu x}{\nu-\mu} \quad\text{and}\quad \frac{\PP_{\nu+1}(x)}{\PP_\nu(x)}
=\frac{(\nu+1)x-r_\nu(x)}{\nu+\mu+1}.$$
These in turn imply that
\begin{align}
(\nu-\mu)(\nu+\mu+1)\T(x)&=(\nu-\mu)(\nu+\mu+1) \left(1-\frac{\PP_{\nu-1}(x)\PP_{\nu+1}(x)}{[\PP_\nu(x)]^2}\right)\noindent\notag\\
&=r_\nu^2(x)-xr_\nu(x) +(\nu-\mu)(\nu+\mu+1)-\nu(\nu+1)x^2 \notag\\
&=\rho_\nu^2(x)+\left(\nu+\frac12\right)^2(1-x^2) -\left(\mu+\frac12\right)^2.	\label{eq:thm1:EQ2}
\end{align}
On the other hand, we have that $r_\nu$ satisfies the next Riccati differential equation
$$(1-x^2)r_\nu'(x)=\mu^2-r_\nu^2(x)-\nu(\nu+1)(1-x^2).$$
Consequently, we obtain that
$$(1-x^2)\rho_\nu'(x)=-(\nu-\mu)(\nu+\mu+1)\T(x) -x\rho_\nu(x)-\left(\mu+\frac12\right).$$
Now, differentiating the expression of $\T(x)$, we obtain
\begin{equation}\label{eq:thm1:EQ3}
(\nu-\mu)(\nu+\mu+1)\T'(x) =2\rho_\nu(x)\rho_\nu'(x)-2\left(\nu+\frac12\right)^2x.
\end{equation}
Let $\alpha$ be a critical point of $\T$ at which $\T(\alpha)>0$ and let us denote $(\nu-\mu)(\nu+\mu+1)\T(\alpha)$ by $\beta$. From \eqref{eq:thm1:EQ2} and \eqref{eq:thm1:EQ3} we obtain
$$\rho_\nu^2(\alpha) =\frac{\alpha^2[\beta+(\mu+\frac12)^2]^2} {(\beta+\mu+\frac12)^2} =\beta+\left(\mu+\frac12\right)^2 -\left(\nu+\frac12\right)^2(1-\alpha^2),$$
which implies that
\begin{equation}\label{eq:thm1:EQ4}
1-\alpha^2 =\frac{\beta(\beta+2\mu)[\beta+(\mu+\frac12)^2]} {(\nu+\frac12)^2(\beta+\mu+\frac12)^2 -[\beta+(\mu+\frac12)^2]^2}=\Phi_{\nu,\mu}(\beta).
\end{equation}
		
Now, we are going to show that $\beta\mapsto\Phi_{\nu,\mu}(\beta)$ is strictly increasing on $(0,(\nu-\mu)(\nu+\mu+1))$. The derivative of $\Phi_{\nu,\mu}$ can be written as
$$\Phi_{\nu,\mu}'(\beta) =\left[\frac{t_{\nu,\mu}(\beta)}{s_{\nu,\mu}(\beta)}\right]' =\frac{t_{\nu,\mu}'(\beta)s_{\nu,\mu}(\beta) -t_{\nu,\mu}(\beta)s_{\nu,\mu}'(\beta)} {[s_{\nu,\mu}(\beta)]^2},$$
where
$$t_{\nu,\mu}(\beta)=\beta^3+\kappa\beta^2+\sigma\beta\quad \mbox{and}\quad s_{\nu,\mu}(\beta)=\gamma_4\beta^2+\gamma_3\beta+\gamma_1,$$
with
$$\kappa = \left(\mu+\frac12\right)^2+ 2\left(\mu+\frac12\right)-1= \mu^2+3\mu+\frac14,\quad \sigma = 2\mu\left(\mu+\frac12\right)^2,$$
$$\gamma_4 = \left(\nu+\frac12\right)^2-1=\left(\nu+\frac32\right)\left(\nu-\frac12\right),\quad \gamma_3 = 2\left(\mu+\frac12\right)\left[\left(\nu+\frac12\right)^2-\left(\mu+\frac12\right)\right]$$
and
$$\gamma_1 = \left(\mu+\frac12\right)^2\left[\left(\nu+\frac12\right)^2-\left(\mu+\frac12\right)^2\right].$$
Observe that all these coefficients are positive for $\mu\geq0$ and $\nu>\mu+1$, except that $\sigma=0$ when $\mu=0$. A direct expansion implies that
$$t_{\nu,\mu}'(\beta)s_{\nu,\mu}(\beta)-t_{\nu,\mu}(\beta)s_{\nu,\mu}'(\beta) =\gamma_4\beta^4+2\gamma_3\beta^3+\gamma_2\beta^2+2\kappa\gamma_1\beta+\sigma\gamma_1,$$
where $\gamma_2=3\gamma_1+\kappa\gamma_3-\sigma\gamma_4$, which can be written as
$$\gamma_2=2\left(\mu+\frac12\right) \left(4\left(\mu+\frac12\right)-1\right) \left(\nu+\frac12\right)^2+\left(\mu+\frac12\right)^2 \left(1-2\left(\mu+\frac12\right) -5\left(\mu+\frac12\right)^2\right).$$
Since $\left(\nu+\frac12\right)-\left(\mu+\frac12\right)=\nu-\mu>1$ and $\mu+\frac12\geq\frac12$ we obtain that
$$\gamma_2> \left(\mu+\frac12\right) \left[3\left(\mu+\frac12\right)^3 +12\left(\mu+\frac12\right)^2 +5\left(\mu+\frac12\right)-2\right]>0.$$
This shows that indeed $\Phi_{\nu,\mu}'(\beta)>0$ for all $\beta>0$. Now, at the minimum point $a_k$ let us use the notation $\beta_k=(\nu-\mu)(\nu+\mu+1)\delta_k$. By equation \eqref{eq:thm1:EQ4} we have $1-a_k^2=\Phi_{\nu,\mu}(\beta_k)$, which, by positive value of $(\nu-\mu)(\nu+\mu+1)$ and strictly increasing  property of $\Phi_{\nu,\mu}$, gives $\delta_i<\delta_j$ if and only if $|a_i|>|a_j|,$ and equality of the minimum values is equivalent to equality of the two distances from the origin. The endpoint values $\Phi_{\nu,\mu}(0)=0$ and $\Phi_{\nu,\mu}((\nu-\mu)(\nu+\mu+1))=1$ follow from direct substitution and are used to establish the upper bound. Indeed, at the minimum point \(a_k\), we have $0<1-a_k^2\leq1.$ Since \(\Phi_{\nu,\mu}\) is strictly increasing on \((0,\infty)\) and continuous at \(0\), it preserves the ordering of its arguments. Hence $0<\beta_k\leq(\nu-\mu)(\nu+\mu+1)$. Therefore, we obtain the inequality $0<\delta_k\leq1.$ Moreover, $\delta_k=1$ if and only if $a_k=0$.
		
Finally, observe that the points $a_1<a_2<\ldots<a_{N-1}$ are strictly ordered. Their absolute values therefore decrease until the origin is reached or passed and then increase. The exact ordering criterion applies to the minimum values. Two equal largest values are possible only for two consecutive minimum points situated at the same distance on opposite sides of zero. Moreover, since $\T(x)\geq\T(a_k)=\delta_k$ for all $x\in(x_k,x_{k+1})$, we obtain
$$\left(\PP_\nu(x)\right)^2-\PP_{\nu-1}(x)\PP_{\nu+1}(x) \geq\delta_k\left(\PP_\nu(x)\right)^2,$$
with equality if and only if $x=a_k$.
\end{proof}
	
\begin{lemma}\label{lemma:derAndInt}
The following result is true
$$\pd{\nu} \left[(1-x^2)\frac{(\PP_\nu)'(x)}{\PP_\nu(x)}\right] =\frac{2\nu+1}{[\PP_\nu(x)]^2} \int_x^1[\PP_\nu(s)]^2\,\diff s.$$
\end{lemma}

\begin{proof}
We differentiate both sides of equation \eqref{eq:LegendreEquation} with respect to $\nu$ and obtain
\begin{equation}\label{eq:lemma:derAndIntEQ1}
\pd{x} \left[(1-x^2)\pdmixed{x}{\nu} \PP_\nu(x)\right] +\left[\nu(\nu+1)-\frac{\mu^2}{1-x^2}\right] \pd{\nu}\PP_\nu(x)+(2\nu+1)\PP_\nu(x)=0.
\end{equation}
Now, we multiply \eqref{eq:lemma:derAndIntEQ1} by $\PP_\nu(x)$ and we multiply \eqref{eq:LegendreEquation} by $\pd{\nu}\PP_\nu(x)$, and we subtract the second resulting equation from the first. Clearly the terms containing $\nu(\nu+1)-\frac{\mu^2}{1-x^2}$ cancel, and we obtain
\begin{equation*}
\PP_\nu(x)\od{x} \left[(1-x^2)\pdmixed{x}{\nu}\PP_\nu(x)\right]-\pd{\nu}\PP_\nu(x) \od{x}\left[(1-x^2)(\PP_\nu)'(x)\right] =-(2\nu+1)[\PP_\nu(x)]^2.
\end{equation*}
We can check that the left-hand side is a total derivative, that is, we have
\begin{equation*}
\od{x}\left[(1-x^2)\left( \PP_\nu(x)\pdmixed{x}{\nu}\PP_\nu(x) -(\PP_\nu)'(x) \pd{\nu}\PP_\nu(x) \right)\right] =-(2\nu+1)[\PP_\nu(x)]^2.
\end{equation*}
If we change here the variable $x$ to $s$ and we integrate both sides of the resulting equation from $x$ to $1$, we obtain that
\begin{equation*}
\left[(1-s^2)\left(\PP_\nu(s)\pdmixed{s}{\nu}\PP_\nu(s)-(\PP_\nu)'(s)\pd{\nu}\PP_\nu(s) \right)\right]_{s=x}^{s=1} =-(2\nu+1)\int_x^1[\PP_\nu(s)]^2\,\diff s.
\end{equation*}
We can show that the boundary term at $s=1$ is zero, because the leading asymptotic term of $\PP_\nu(s)$ at $s=1$ is independent of $\nu$. Consequently, differentiation with respect to $\nu$ produces a term of higher order, and the Wronskian expression multiplied by $1-s^2$ tends to zero. Therefore, we arrive at
\begin{equation}\label{eq:degreeDerivativeEQ2}
(1-x^2)\left(\PP_\nu(x) \pdmixed{x}{\nu}\PP_\nu(x) -(\PP_\nu)'(x) \pd{\nu}\PP_\nu(x)\right)=(2\nu+1)\int_x^1[\PP_\nu(s)]^2\,\diff s.
\end{equation}
On the other hand, the quotient rule implies that
\begin{equation*}
\pd{\nu} \left[(1-x^2)\frac{(\PP_\nu)'(x)}{\PP_\nu(x)}\right] =\frac{1-x^2}{[\PP_\nu(x)]^2} \left[\PP_\nu(x)\pdmixed{x}{\nu}\PP_\nu(x) -(\PP_\nu)'(x) \pd{\nu}\PP_\nu(x)\right].
\end{equation*}
and consequently we indeed have the required identity.
\end{proof}
	
The next result is not used in the proof of the main theorem, however may be of independent interest. 

\begin{corollary}
If $x_k=x_k(\nu)$ is a zero of $\PP_\nu$, then we have
$$\od{\nu}x_k(\nu) =\frac{(2\nu+1)\displaystyle\int_{x_k}^1[\PP_\nu(s)]^2\,\diff s} {(1-x_k^2)\left[(\PP_\nu)'(x_k)\right]^2}>0.$$
\end{corollary}

\begin{proof}
The zeros $x_k(\nu)$ satisfy the equation
$$\PP_\nu(x_k(\nu))=0.$$
If we differentiate both sides with respect to $\nu$, we obtain
$$\pd{\nu}\PP_\nu(x_k) +(\PP_\nu)'(x_k) \od{\nu}x_k(\nu)=0$$
and therefore
$$\od{\nu}x_k(\nu) =-\frac{\pd{\nu}\PP_\nu(x_k)} {(\PP_\nu)'(x_k)}.$$
From \eqref{eq:degreeDerivativeEQ2}, putting $x=x_k$, we arrive at
$$-(1-x_k^2)(\PP_\nu)'(x_k) \pd{\nu}\PP_\nu(x_k) =(2\nu+1)\int_{x_k}^1[\PP_\nu(s)]^2\,\diff s$$
and thus we have the required identity.
\end{proof}
	
\begin{lemma}\label{lemma:derivativeofminimum}
Let $\mu\geq0$ and $\nu>\mu+1$, and set $\omega=(\nu-\mu)(\nu+\mu+1)$. Along each internal branch,
the minimum value $\delta_k(\nu)$ satisfies
\begin{equation}\label{eq:derivativeofminimum}
\delta_k'(\nu)=\frac{(2\nu+1)a_k}{\omega^2}\left[a_k\left(\left(\mu+\tfrac12\right)^2-\varphi_k^2(\nu,\mu)\right)-
\frac{2\omega\varphi_k(\nu,\mu)}{[\PP_\nu(a_k)]^2}\int_{a_k}^1[\PP_\nu(s)]^2\,\diff s\right],
\end{equation}
where $$\varphi_k(\nu,\mu)=\frac{\omega\delta_k(\nu)+\left(\mu+\tfrac12\right)^2}{\omega\delta_k(\nu)+\mu+\tfrac12}.$$
Moreover, $\left(\mu+\tfrac12\right)^2-\varphi_k^2(\nu,\mu)$ has the same sign
as $\mu-\tfrac12$.
\end{lemma}

\begin{proof}
Combining \eqref{eq:thm1:EQ3} with the Riccati differential equation for $\rho_\nu$ at $x=a_k$, together with the quadratic identity \eqref{eq:thm1:EQ2}, we arrive at
\begin{equation}\label{eq:criticalpointidentity}
\rho_\nu(a_k)=-a_k\varphi_k(\nu,\mu).
\end{equation}
We now differentiate the quadratic identity \eqref{eq:thm1:EQ2} with respect to $\nu$, keeping $x=a_k$ fixed. This is justified because $\delta_k(\nu)=\T(a_k(\nu))$. Therefore, we have
$$\delta_k'(\nu) =\pd{\nu} \T(a_k) +\pd{x} \T(a_k)a_k'(\nu) =\pd{\nu} \T(a_k),$$
since $\T'(a_k)=0$. Differentiation gives
$$(2\nu+1)\delta_k +(\nu-\mu)(\nu+\mu+1)\delta_k'(\nu)=2\rho_\nu(a_k) \left.\pd{\nu}r_\nu(x) \right|_{x=a_k}+(2\nu+1)(1-a_k^2).$$
Finally, solving for $\delta_k'(\nu)$ and using \eqref{eq:criticalpointidentity}, together with Lemma \ref{lemma:derAndInt}, we obtain the stated derivative formula. It remains to be proved that the assertion about the sign holds. Direct subtraction gives
$$\varphi_k(\nu,\mu)-\left(\mu+\frac12\right) =\frac{(\nu-\mu)(\nu+\mu+1)\delta_k \left(\frac12-\mu\right)} {(\nu-\mu)(\nu+\mu+1)\delta_k+\mu+\frac12}.$$
The denominator is positive, and $\delta_k>0$. Hence the difference has the sign of $\frac12-\mu$. The sum of $\varphi_k(\nu,\mu)$ and $\mu+\frac12$ is positive. Factoring the difference of squares now gives
$$\left(\mu+\frac12\right)^2-\varphi_k^2(\nu,\mu) =\left[\mu+\frac12-\varphi_k(\nu,\mu)\right] \left[\mu+\frac12+\varphi_k(\nu,\mu)\right].$$
The second factor is positive on the right-hand side, while the first factor has the sign of $\mu-\frac12$. This proves the sign assertion.
\end{proof}
	
\begin{lemma}\label{lemma:Picone}
With the notation of Lemma \ref{lemma:derivativeofminimum}, we have
\[\frac{\omega}{[\PP_\nu(a_k)]^2}\int_{a_k}^1[\PP_\nu(s)]^2\,\diff s= a_k\bigl[\mu+\tfrac12-\varphi_k(\nu,\mu)\bigr]
		+\frac{\omega^2}{[\PP_\nu(a_k)]^2}\int_{a_k}^1[\mathsf{P}_\nu^{-\mu-1}(s)]^2\,\diff s.\]
\end{lemma}
	
\begin{proof}
We use the change of variables $x=\tanh t$. In view of the differential equation \eqref{eq:LegendreEquation}, the transformed Ferrers function $\PP_\nu(\tanh t)$ satisfies
\begin{equation*}\label{eq:PiconeEQ1}
\odtwo{t}\PP_\nu(\tanh t) +\left[\nu(\nu+1)\operatorname{sech}^2(t)-\mu^2\right] \PP_\nu(\tanh t)=0.
\end{equation*}
The comparison function $\operatorname{sech}^{\mu}(t)$ satisfies
\begin{equation*}\label{eq:PiconeEQ2}
\odtwo{t}\operatorname{sech}^{\mu}(t) +\left[\mu(\mu+1)\operatorname{sech}^2(t)-\mu^2\right] \operatorname{sech}^{\mu}(t)=0.
\end{equation*}
Thus, by using Picone's identity,\footnote{For two functions satisfying $u''(t)+q_1(t)u(t)=0$ and $v''(t)+q_2(t)v(t)=0$, with $v(t)\ne0$, Picone's identity \cite[Lemma 31.3]{AgarwalORegan} reads
$$\od{t}\left[u(t)u'(t) -u^2(t)\frac{v'(t)}{v(t)}\right] =\left[u'(t)-u(t)\frac{v'(t)}{v(t)}\right]^2 -(q_1(t)-q_2(t))u^2(t).$$ Classically, Picone's identity is used in Sturm comparison theory to compare the zeros of two solutions. In our investigation concerning Ferrers functions we are using it more quantitatively: after integration, it gives an exact relation between two square integrals.} we arrive at
\begin{align}
&\od{t}\left[ \PP_\nu(\tanh t)\od{t}\PP_\nu(\tanh t) -[\PP_\nu(\tanh t)]^2 \frac{\od{t}\operatorname{sech}^{\mu}(t)} {\operatorname{sech}^{\mu}(t)} \right]\notag\\
&\quad=\left[ \od{t}\PP_\nu(\tanh t) -\PP_\nu(\tanh t) \frac{\od{t}\operatorname{sech}^{\mu}(t)} {\operatorname{sech}^{\mu}(t)} \right]^2 -(\nu-\mu)(\nu+\mu+1) \operatorname{sech}^2(t)[\PP_\nu(\tanh t)]^2.
\label{eq:PiconeEQ3}
\end{align}
Now, observe that
$$\frac{\od{t}\operatorname{sech}^{\mu}(t)} {\operatorname{sech}^{\mu}(t)} =-\mu\tanh t.$$
On the other hand, by using the chain rule, we have
$$\od{t}\PP_\nu(\tanh t) =(1-\tanh^2 t) (\PP_\nu)'(\tanh t),$$
and
\begin{equation*}\label{eq:PiconeEQ4}
(1-x^2)(\PP_\nu)'(x) +\mu x\PP_\nu(x) =(\nu-\mu)(\nu+\mu+1)\sqrt{1-x^2} \mathsf{P}_\nu^{-\mu-1}(x).
\end{equation*}
Consequently, the square in Picone's identity \eqref{eq:PiconeEQ3} becomes
$$[(\nu-\mu)(\nu+\mu+1)]^2 (1-\tanh^2 t) [\mathsf{P}_\nu^{-\mu-1}(\tanh t)]^2.$$
Now, we integrate Picone's identity from $t=\operatorname{arctanh}a_k$ to $+\infty$. The boundary expression at $+\infty$ vanishes because $t\to+\infty$ corresponds to $x\nearrow1$, where the endpoint behaviour of the Ferrers function \cite[eq. 14.8.1]{nist} applies. After integration, Picone's formula implies that
\begin{align*}
&(\nu-\mu)(\nu+\mu+1) \int_{\operatorname{arctanh}a_k}^{\infty} \operatorname{sech}^2(t) [\PP_\nu(\tanh t)]^2\,\diff t\\
&\quad=\PP_\nu(a_k) \left[(1-a_k^2) (\PP_\nu)'(a_k) +\mu a_k\PP_\nu(a_k)\right]\\
&\qquad+[(\nu-\mu)(\nu+\mu+1)]^2 \int_{\operatorname{arctanh}a_k}^{\infty} (1-\tanh^2 t) [\mathsf{P}_\nu^{-\mu-1}(\tanh t)]^2\,\diff t.
\end{align*}
Since $\diff x=\operatorname{sech}^2(t)\,\diff t =(1-\tanh^2 t)\,\diff t$, the two integrals become ordinary integrals in $x$, that is,
\begin{align*}
&(\nu-\mu)(\nu+\mu+1) \int_{a_k}^1[\PP_\nu(x)]^2\,\diff x\\
&\quad=\PP_\nu(a_k) \left[(1-a_k^2) (\PP_\nu)'(a_k) +\mu a_k\PP_\nu(a_k)\right] +[(\nu-\mu)(\nu+\mu+1)]^2 \int_{a_k}^1[\mathsf{P}_\nu^{-\mu-1}(x)]^2\,\diff x.
\end{align*}
However, in view of \eqref{eq:criticalpointidentity}, at a minimum point we have
$$(1-a_k^2) \frac{(\PP_\nu)'(a_k)} {\PP_\nu(a_k)} +\mu a_k =a_k\left[\mu+\frac12-\varphi_k(\nu,\mu)\right].$$
Division by $[\PP_\nu(a_k)]^2$ proves the stated identity.
\end{proof}
	
\begin{proof}[\bf Proof of Theorem \ref{thm:monotonicity}]
From Lemma \ref{lemma:Picone}, the expression in the square brackets in the derivative formula \eqref{eq:derivativeofminimum} equals
$$-\left[\frac{2\left((\nu-\mu)(\nu+\mu+1)\right)^2} {[\PP_\nu(a_k)]^2} \varphi_k(\nu,\mu)
\int_{a_k}^1[\mathsf{P}_\nu^{-\mu-1}(s)]^2\,\diff s-a_k\left(\mu+\frac12-\varphi_k(\nu,\mu)\right)^2\right].$$
The first term inside the square brackets in the above expression is strictly positive, since $\varphi_k(\nu,\mu)>0$ and $\mathsf{P}_\nu^{-\mu-1}$ is not identically zero. If $a_k<0$, then the second term is nonnegative. Therefore, the entire expression inside the square brackets is strictly positive, and consequently $\delta_k'(\nu)>0$.
		
If $a_k>0$ and $\mu\in[0,\frac12]$, then the first term inside the square brackets in \eqref{eq:derivativeofminimum} is strictly negative, since $(\nu-\mu)(\nu+\mu+1)>0$ and
$$\frac{2\nu+1}{[\PP_\nu(a_k)]^2} \int_{a_k}^1[\PP_\nu(s)]^2\,\diff s>0.$$
On the other hand, in view of Lemma \ref{lemma:derivativeofminimum}, we have
$$\left(\mu+\frac12\right)^2-\varphi_k^2(\nu,\mu) \leq0$$
whenever $\mu\in[0,\frac12]$. Since $(\nu+\frac12)a_k>0$, the second term inside the square brackets in \eqref{eq:derivativeofminimum} is nonpositive. Their sum is clearly strictly negative. Therefore, $\delta_k'(\nu)<0$.
		
Finally, if $a_k=0$, then since the exact derivative formula \eqref{eq:derivativeofminimum} contains the factor $2a_k$, we arrive at $\delta_k'(\nu)=0$. This proves the theorem.
\end{proof}

\end{document}